\documentclass[a4paper, 11pt]{article}
\usepackage{amsmath,amssymb,amsthm,mathtools}
\usepackage{booktabs,enumitem,graphicx}
\usepackage[colorlinks=true,linkcolor=blue,citecolor=blue,urlcolor=blue]{hyperref}
\usepackage[capitalise]{cleveref}

\newtheorem{theorem}{Theorem}[section]
\newtheorem{lemma}[theorem]{Lemma}
\newtheorem{proposition}[theorem]{Proposition}

\theoremstyle{definition}

\newtheorem{construction}[theorem]{Construction}
\newtheorem{example}[theorem]{Example}
\theoremstyle{remark}
\newtheorem{remark}[theorem]{Remark}

\newcommand{\F}{\mathbb{F}}
\newcommand{\Z}{\mathbb{Z}}
\newcommand{\BGW}{\mathrm{BGW}}
\newcommand{\SRG}{\mathrm{SRG}}
\newcommand{\DDG}{\mathrm{DDG}}
\newcommand{\AG}{\mathrm{AG}}

\title{Inflating divisible design graphs of Kabanov type\\ by balanced generalized weighing matrices}

\author{Keita Ishizuka\thanks{Information Technology R\&D Center, Mitsubishi Electric Corporation, Kanagawa, Japan. \texttt{keitaishizuka1994@gmail.com}}
~and
Hadi Kharaghani\thanks{Department of Mathematics and Computer Science, University of Lethbridge, Lethbridge, Alberta, T1K 3M4, Canada. \texttt{kharaghani@uleth.ca}}}
\date{\today}

\begin{document}
\maketitle

\begin{abstract}
Ionin and Kharaghani inflated symmetric designs built from the hyperplanes of an affine space by balanced generalized weighing matrices and obtained strongly regular graphs. We extend this inflation to symmetric divisible designs and apply it to Kabanov's divisible design graphs of \(\AG(e,p)\), \(p\) an odd prime: after a rearrangement of the blocks, it applies when the bijections are the maps \(z\mapsto c-z\). As a result, whenever \(\kappa=(p^e-1)/(p-1)\) is a prime power, every difference set \(S\) in \(\Z_p\) and every \(t\ge1\) give a divisible design graph on \(p^e(\kappa^{4t}-1)/(\kappa-1)\) vertices, which is proper for \(|S|\ge2\). The smallest new example has parameters \((765,384,240,192,85,9)\).
\end{abstract}

\noindent Keywords: divisible design graph, strongly regular graph, balanced generalized weighing matrix, affine design, difference set

\section{Introduction}

A divisible design graph (DDG) with parameters \((v,k,\lambda_1,\lambda_2,m,n)\) is a \(k\)-regular graph on \(v=mn\) vertices whose vertex set is partitioned into \(m\) classes of size \(n\) such that two distinct vertices have \(\lambda_1\) common neighbours if they lie in the same class and \(\lambda_2\) common neighbours otherwise~\cite{HKM2011}. If \(\lambda_1=\lambda_2\), the graph is strongly regular with \(\lambda=\mu\); a DDG with \(m>1\), \(n>1\) and \(\lambda_1\ne\lambda_2\) is called proper. Haemers, Kharaghani and Meulenberg~\cite{HKM2011} gave many constructions, among them two from symmetric balanced generalized weighing matrices~\cite[Theorems~4.17 and~4.18]{HKM2011}, and many further constructions have appeared since; see~\cite{PS2022,Kabanov2022,Kabanov2026DM,Kabanov2026JCD,DGHS2024,BG2024,MR2026,Ryabov2026,DGMX2026,DGX2026} and the references there. This paper combines two of them.

The first is due to Ionin and Kharaghani~\cite{IK2003}. They take a set \(\mathcal M\) of symmetric designs on which a group \(G\) acts, and a symmetric balanced generalized weighing matrix \(W\) over \(G\) with zero diagonal, and replace every entry \(\alpha\) of \(W\) by the image under \(\alpha\) of one design of \(\mathcal M\). We call this inflation. With designs built from the hyperplanes of an affine space and their translates~\cite[Section~4]{IK2003}, it gives four families of strongly regular graphs.

The second is due to Kabanov~\cite{Kabanov2026JCD}, who arranged copies of affine designs according to a symmetric design: two vertices in different copies are adjacent if one lies in the image, under a prescribed bijection between parallel classes, of the block through the other. In~\cite{IK2026} we wrote these graphs as block matrices whose blocks are products of incidence matrices of parallel classes and permutation matrices. Shifting the bijections by translations decomposes the graph \(N\otimes J\) into Kabanov's graphs, and the union of the graphs indexed by a set \(S\) of shifts is again a DDG exactly when \(S\) is a difference set~\cite[Proposition~5.4]{IK2026}.

For the hyperplanes of an affine space the two constructions use the same blocks~\cite[after Corollary~4.4]{IK2026}. We ask whether the inflation of Ionin and Kharaghani can be applied to Kabanov's graphs and their unions over difference sets, and answer this for the hyperplane designs of \(\AG(e,p)\), \(p\) an odd prime. Our contributions are as follows.
\begin{enumerate}[label=(\arabic*)]
\item An inflation theorem for symmetric divisible designs (\cref{thm:inflation}), which extends~\cite[Theorem~3.2]{IK2003} from symmetric designs to symmetric divisible designs.
\item The family of shifts of a Kabanov graph cannot be inflated, because all its members vanish on the same diagonal blocks (\cref{prop:obstruction}).
\item After replacing the symmetric design \(J-I\) of Kabanov's construction by \(J-Q\) for the permutation matrix \(Q\) of an involution and arranging the blocks back-circulantly, the graphs with a symmetric table and the bijections \(z\mapsto c-z\) can be inflated (\cref{prop:JQ,lem:family}). In such an arrangement no other bijections are possible (\cref{lem:symblock,prop:forced}).
\item If \(\kappa=(p^e-1)/(p-1)\) is a prime power, then for every \((p,s,\mu)\) difference set \(S\) in \(\Z_p\) with \(1\le s\le p-1\) and every \(t\ge1\) there is a DDG with parameters
\[
\begin{gathered}
v=p^e\tfrac{\kappa^{4t}-1}{\kappa-1},\quad k=s\kappa^{4t-1}p^{e-1},\quad \lambda_1=\kappa^{4t-2}p^{e-1}\bigl(\kappa's+(\kappa-\kappa')\mu\bigr),\\
\lambda_2=s^2\kappa^{4t-2}(\kappa-1)p^{e-2},\quad m=\tfrac{\kappa^{4t}-1}{\kappa-1},\quad n=p^e,
\end{gathered}
\]
where \(\kappa'=(p^{e-1}-1)/(p-1)\) (\cref{thm:main}). For \(s=1\) these are the strongly regular graphs of~\cite[Theorem~5.1]{IK2003}. For \(s\ge2\) they are proper DDGs, each the edge-disjoint union of \(s\) of those strongly regular graphs (\cref{prop:union}), and we have not found their parameters among the known constructions of DDGs (\cref{sec:examples}).
\end{enumerate}
The smallest new example is a \(\DDG(765,384,240,192,85,9)\), obtained by rearranging the blocks of Kabanov's \(\DDG(45,\allowbreak24,\allowbreak15,\allowbreak12,\allowbreak5,\allowbreak9)\); it is worked out step by step in \cref{app:765}. For \(p=7\) and the quadratic residues \(S=\{1,2,4\}\), the \(\DDG(441,168,70,63,9,49)\) of~\cite[Example~5.5]{IK2026} leads to a \(\DDG(28665,\allowbreak10752,\allowbreak4480,\allowbreak4032,\allowbreak585,\allowbreak49)\).

The restriction to the bijections \(z\mapsto c-z\) comes from our arrangement of the blocks, in which the blocks in positions \((i,j)\) and \((j,i)\) coincide. Kabanov's graphs with other bijections have the same parameters, but we do not know an arrangement or a group action that would allow us to inflate them; see \cref{rem:other}.

\section{Preliminaries}\label{sec:prelim}

Throughout, \(I_v\), \(J_v\) and \(O_v\) denote the identity, all-ones and zero matrices of order \(v\); subscripts are dropped when the order is clear. For integers \(m,n\ge1\) let \(B_{m,n}=I_m\otimes J_n\). We use the notation of~\cite{IK2026} for permutation matrices: for a permutation \(\sigma\) of \(\F_p\), \(P_\sigma\) is the \(p\times p\) matrix with \(P_\sigma[c,d]=1\) if and only if \(d=\sigma(c)\), so that
\[
P_\sigma P_\tau=P_{\tau\circ\sigma},\qquad P_\sigma^T=P_{\sigma^{-1}},\qquad P_\sigma J=JP_\sigma=J .
\]
Let \(U=P_{z\mapsto z+1}\), so that \(U^g[c,d]=1\) if and only if \(d=c+g\), and for \(S\subseteq\Z_p=\F_p\) put \(D_S=\sum_{g\in S}U^g\).

\subsection{Divisible designs and divisible design graphs}
A symmetric divisible design with parameters \((v,k,\lambda_1,\lambda_2,m,n)\) consists of \(v=mn\) points, partitioned into \(m\) classes of size \(n\), and \(v\) blocks of size \(k\), such that two distinct points lie in \(\lambda_1\) common blocks if they are in the same class and in \(\lambda_2\) common blocks otherwise. Such designs are also called group divisible designs, with groups in place of classes. In terms of an incidence matrix \(X\) of order \(v\), with the points ordered class by class, the condition is
\begin{equation}\label{eq:ddg}
XX^{T}=kI+\lambda_1(B_{m,n}-I)+\lambda_2(J-B_{m,n}),
\end{equation}
since the diagonal entries of \(XX^T\) are the row sums of \(X\). In this paper \(X\) is always symmetric. A graph is a \(\DDG(v,k,\lambda_1,\lambda_2,m,n)\) exactly when its adjacency matrix \(X\), which is symmetric with zero diagonal, satisfies~\eqref{eq:ddg}~\cite{HKM2011}.

If \(\lambda_1=k\), then two vertices in the same class have the same neighbours, so \(X=X'\otimes J_n\) for a matrix \(X'\) of order \(m\), and \(X'\) is the adjacency matrix of a strongly regular graph~\cite[Proposition~4.5]{HKM2011}; we exclude this trivial case.

\subsection{Balanced generalized weighing matrices}
Let \(G\) be a finite abelian group. A balanced generalized weighing matrix \(\BGW(w,l,\mu)\) over \(G\) is a \(w\times w\) matrix \(W=[\alpha_{ij}]\) with entries in \(G\cup\{0\}\) such that every row contains exactly \(l\) nonzero entries and, for any two distinct rows \(i\ne h\), the multiset \(\{\alpha_{ij}\alpha_{hj}^{-1}:\alpha_{ij}\ne0\ne\alpha_{hj}\}\) contains every element of \(G\) exactly \(\mu/|G|\) times. Then \(l(l-1)=\mu(w-1)\).

If \(\mathcal M\) is a set of \(v\times v\) matrices and \(G\) acts on \(\mathcal M\), then for \(X\in\mathcal M\) we write, as in~\cite{IK2003}, \(W\otimes X\) for the \(w\times w\) block matrix whose \((i,j)\) block is \(\alpha_{ij}X\), the image of \(X\) under \(\alpha_{ij}\), if \(\alpha_{ij}\ne0\), and \(O_v\) if \(\alpha_{ij}=0\).

\begin{theorem}[{\cite[Theorem~2.3]{IK2003}}]\label{thm:bgw}
Let \(q\) be a prime power, \(N\) a divisor of \(q-1\) and \(G\) a cyclic group of order \(N\). If \(q(q-1)/N\) is even, then for every positive integer \(t\) there is a symmetric
\[
\BGW\Bigl(\frac{q^{2t}-1}{q-1},\,q^{2t-1},\,q^{2t-1}-q^{2t-2}\Bigr)
\]
over \(G\) with zero diagonal.
\end{theorem}

For \(t=1\) the proof of~\cite[Theorem~2.3]{IK2003} gives the matrix explicitly: if \(\F_q=\{a_1,\dots,a_q\}\), the matrix \(U\) of order \(q+1\) with \(U_{ij}=a_i-a_j\) and \(U_{i,q+1}=1\), \(U_{q+1,j}=-1\) for \(i,j\le q\) and \(U_{q+1,q+1}=0\) is a \(\BGW(q+1,q,q-1)\) over \(\F_q^*\), and raising its entries to the power \((q-1)/N\) gives the required matrix over the subgroup of order \(N\).

\subsection{Kabanov's graphs as block matrices}\label{sec:kabanov}
We recall Kabanov's graphs for the hyperplanes of \(\AG(e,p)\) in the form of~\cite{IK2026}. Throughout, \(p\) is an odd prime, \(e\ge2\), \(n=p^e\), \(V=\F_p^e\), and
\[
\kappa=\frac{p^e-1}{p-1},\qquad \kappa'=\frac{p^{e-1}-1}{p-1}.
\]
Fix nonzero vectors \(\nu_1,\dots,\nu_\kappa\in V\), one on each line through \(0\), and let \(H_u=\{x\in V:\nu_u\cdot x=0\}\). For \(u\in[\kappa]\) let \(R_u\) be the \(p\times n\) matrix with \(R_u[c,x]=1\) if and only if \(\nu_u\cdot x=c\), for \(c\in\F_p\) and \(x\in V\). Its rows are the hyperplanes parallel to \(H_u\), so \(R_1,\dots,R_\kappa\) are the incidence matrices of the \(\kappa\) parallel classes of hyperplanes.

\begin{lemma}[{\cite[Definition~2.2 and Lemma~2.3]{IK2026}}]\label[lemma]{lem:system}
For \(u\ne u'\) in \([\kappa]\),
\begin{equation}\label{eq:system}
\begin{gathered}
R_uR_u^T=p^{e-1}I_p,\qquad R_uR_{u'}^T=p^{e-2}J_p,\qquad R_u^TJ_pR_{u'}=J_n,\\
\sum_{u=1}^{\kappa}R_u^TR_u=p^{e-1}I_n+\kappa'J_n .
\end{gathered}
\end{equation}
\end{lemma}

Moreover \((R_u^TYR_{u'})[x,y]=Y[\nu_u\cdot x,\nu_{u'}\cdot y]\) for every \(p\times p\) matrix \(Y\), because the only \(1\) in the column \(x\) of \(R_u\) is in row \(\nu_u\cdot x\). In particular \(R_u^TR_u[x,y]=1\) if and only if \(x-y\in H_u\).

\begin{construction}[{\cite[Construction~4.1]{IK2026}}]\label[construction]{con:kabanov}
Let \(N\) be a symmetric incidence matrix with zero diagonal of a symmetric \((v,\kappa,\lambda)\) design. Let \(e(i,j)\in[\kappa]\) be defined for \(N_{ij}=1\) such that for every \(i\) the map \(j\mapsto e(i,j)\) is a bijection from \(\{j:N_{ij}=1\}\) onto \([\kappa]\), and let \(\sigma_{ij}\) be permutations of \(\F_p\), defined for \(N_{ij}=1\), with \(\sigma_{ji}=\sigma_{ij}^{-1}\). Let \(\Gamma\) be the \(vn\times vn\) block matrix with \((i,j)\) block
\[
N_{ij}\,R_{e(i,j)}^T\,P_{\sigma_{ij}}\,R_{e(j,i)} .
\]
\end{construction}

By \cref{lem:system}, a point \(x\) of the \(i\)-th copy of \(V\) is adjacent to a point \(y\) of the \(j\)-th copy if and only if \(\nu_{e(j,i)}\cdot y=\sigma_{ij}(\nu_{e(i,j)}\cdot x)\), that is, \(y\) lies in the image under \(\sigma_{ij}\) of the hyperplane of the class \(e(i,j)\) through \(x\). This is Kabanov's rule~\cite{Kabanov2026JCD}, and \(\Gamma\) is Kabanov's graph~\cite[Proposition~4.3]{IK2026}. By~\cite[Theorem~4.2]{IK2026}, \(\Gamma\) is a DDG with \(v\) classes of size \(n\), and it is strongly regular if \(N=J-I\).

Fix a total order on \([v]\). For \(g\in\Z_p\) let \(\Gamma_g\) be the graph of \cref{con:kabanov} in which \(\sigma_{ij}\) is replaced by \(\sigma_{ij}\) followed by the translation \(z\mapsto z+g\) for \(i<j\), and \(\sigma_{ji}\) by the inverse~\cite[Section~5]{IK2026}. For \(S\subseteq\Z_p\) let \(\Gamma_S=\sum_{g\in S}\Gamma_g\). Since \(P_{\sigma}U^g\) is the permutation matrix of \(\sigma\) followed by \(z\mapsto z+g\), the \((i,j)\) block of \(\Gamma_S\) for \(i<j\) is
\[
N_{ij}\,R_{e(i,j)}^T\,P_{\sigma_{ij}}D_S\,R_{e(j,i)},
\]
and the \((j,i)\) block is its transpose. Thus \(\Gamma_{\{0\}}=\Gamma\), and \(\Gamma_{\Z_p\setminus\{0\}}=N\otimes J_n-\Gamma\) is the graph \(\Gamma'\) of~\cite[Theorem~4.2]{IK2026}. A subset \(S\subseteq\Z_p\) of size \(s\) is a \((p,s,\mu)\) difference set if every nonzero element of \(\Z_p\) is a difference of two elements of \(S\) in exactly \(\mu\) ways; we include the trivial cases \(s\in\{1,p-1,p\}\), with \(\mu=s(s-1)/(p-1)\). Then \(D_SD_S^T=(s-\mu)I+\mu J\).

\begin{theorem}[{\cite[Theorem~5.1 and Proposition~5.4]{IK2026}}]\label{thm:shifts}
In the notation above, the following hold.
\begin{enumerate}[label=(\alph*)]
\item For some function \(F\) on \(\Z_p\),
\begin{equation}\label{eq:shifts}
\sum_{g\in\Z_p}\Gamma_g=N\otimes J_n,\qquad \Gamma_g\Gamma_h=F(h-g)\quad(g,h\in\Z_p).
\end{equation}
\item \(\Gamma_S\) is a DDG if and only if \(S\) is a difference set, and then its parameters are
\begin{equation}\label{eq:param}
\begin{gathered}
k=s\kappa p^{e-1},\qquad \lambda_1=p^{e-1}\bigl(\kappa's+(\kappa-\kappa')\mu\bigr),\\
\lambda_2=s^2p^{e-2}\lambda,\qquad m=v,\qquad n=p^e .
\end{gathered}
\end{equation}
\end{enumerate}
\end{theorem}

\section{An inflation theorem for symmetric divisible designs}\label{sec:inflation}

Ionin and Kharaghani proved the following~\cite[Theorem~3.2]{IK2003}. Let \(\mathcal M\) be a nonempty set of symmetric incidence matrices of symmetric \((v,k,\lambda)\) designs with \(v>k>\lambda\), let \(S\) be a group of bijections of \(\mathcal M\) satisfying conditions (i) and (ii) below, and let \(W\) be a symmetric \(\BGW(w,l,\mu)\) over \(S\) with zero diagonal. If \(k^2\mu=v\lambda l\), then \(W\otimes N\) is the adjacency matrix of an \(\SRG(vw,kl,\lambda l,\lambda l)\) for every \(N\in\mathcal M\). The following theorem replaces symmetric designs by symmetric divisible designs. For an abelian group and \(\lambda_1=\lambda_2=\lambda\) it is the theorem above.

\begin{theorem}\label{thm:inflation}
Let \(\mathcal M\) be a nonempty set of symmetric \((0,1)\)-matrices of order \(v=gn\), and let \(G\) be a finite abelian group acting on \(\mathcal M\) such that
\begin{enumerate}[label=(\roman*)]
\item \((\sigma X)(\sigma Y)^T=XY^T\) for all \(\sigma\in G\) and \(X,Y\in\mathcal M\), and
\item \(\sum_{\sigma\in G}\sigma X\) is a constant matrix for every \(X\in\mathcal M\).
\end{enumerate}
Suppose that some \(X\in\mathcal M\) satisfies~\eqref{eq:ddg} with \(B=B_{g,n}\) and integers \(k,\lambda_1,\lambda_2\), that is, \(X\) is an incidence matrix of a symmetric divisible design with parameters \((v,k,\lambda_1,\lambda_2,g,n)\). Let \(W\) be a symmetric \(\BGW(w,l,\mu)\) over \(G\) with zero diagonal, and suppose that
\begin{equation}\label{eq:cond}
\mu k^2=vl\lambda_2 .
\end{equation}
Then \(W\otimes X\) is the adjacency matrix of a \(\DDG(wv,\,kl,\,l\lambda_1,\,l\lambda_2,\,wg,\,n)\). Its \(wg\) classes are obtained by splitting each of the \(w\) block rows of \(W\otimes X\), of size \(v=gn\), into the \(g\) classes of size \(n\) of \(X\).
\end{theorem}

\begin{proof}
By (i), every \(\sigma X\) satisfies~\eqref{eq:ddg}, so it has constant row sum \(k\), and (ii) gives \(\sum_{\sigma\in G}\sigma X=\frac{k|G|}{v}J\). Let \(W=[\alpha_{ij}]\). The matrix \(W\otimes X\) is a \((0,1)\)-matrix; it is symmetric because \(W\) is symmetric and every \(\alpha_{ij}X\) is symmetric, and it has zero diagonal because \(W\) has zero diagonal. The \((i,i)\) block of \((W\otimes X)^2\) is \(\sum_j(\alpha_{ij}X)(\alpha_{ij}X)^T=lXX^T\) by (i). For \(i\ne h\), the \((i,h)\) block is
\[
\begin{aligned}
\sum_{j}(\alpha_{ij}X)(\alpha_{hj}X)^T&=\sum_{j}(\alpha_{hj}^{-1}\alpha_{ij}X)X^T=\frac{\mu}{|G|}\sum_{\sigma\in G}(\sigma X)X^T\\
&=\frac{\mu}{|G|}\cdot\frac{k|G|}{v}JX^T=\frac{\mu k^2}{v}J,
\end{aligned}
\]
where the sums run over the \(j\) with \(\alpha_{ij}\ne0\ne\alpha_{hj}\), the first equality is (i) applied with \(\alpha_{hj}^{-1}\), and the second is the balance of \(W\). By~\eqref{eq:cond} this block is \(l\lambda_2J\). Hence, with \(B'=I_w\otimes B_{g,n}=B_{wg,n}\),
\[
\begin{aligned}
(W\otimes X)^2&=I_w\otimes\bigl(lkI+l\lambda_1(B-I)+l\lambda_2(J-B)\bigr)+l\lambda_2(J-I_w\otimes J_v)\\
&=lkI+l\lambda_1(B'-I)+l\lambda_2(J-B').
\end{aligned}\qedhere
\]
\end{proof}

\begin{remark}\label[remark]{rem:q}
If \(W\) is the matrix of \cref{thm:bgw}, then \(\mu/l=(q-1)/q\), and~\eqref{eq:cond} becomes \(q=k^2/(k^2-v\lambda_2)\). For a symmetric design \(k^2-v\lambda=k-\lambda\), and this is the condition \(q=k^2/(k-\lambda)\) of~\cite[Remark~3.2]{IK2003}. Thus a family \(\mathcal M\) as in \cref{thm:inflation} with a cyclic group \(G\) of order \(N\) can be inflated by \cref{thm:bgw} as soon as \(q=k^2/(k^2-v\lambda_2)\) is a prime power, \(N\) divides \(q-1\) and \(q(q-1)/N\) is even. Any other symmetric \(\BGW\) over \(G\) with zero diagonal whose parameters satisfy~\eqref{eq:cond} can be used instead. The matrix \(X\) itself need not have zero diagonal; in the families below it has nonzero diagonal entries, so it is not the adjacency matrix of a graph, and the zero diagonal of \(W\) removes them.
\end{remark}

\section{Which of Kabanov's graphs can be inflated}\label{sec:family}

We keep the notation of \cref{sec:kabanov}, and let \(S\subseteq\Z_p\) be a \((p,s,\mu)\) difference set with \(1\le s\le p-1\). By \cref{thm:shifts}, \(\Gamma_S\) is a DDG. We ask whether \cref{thm:inflation} applies to it, that is, whether \(\Gamma_S\), or a matrix with the same parameters built from the same blocks, lies in a family \(\mathcal M\) with a group \(G\) satisfying conditions (i) and (ii).

\subsection{The shifted family cannot be inflated}
The natural family to which one would apply \cref{thm:inflation} is the family of shifts of \(\Gamma_S\), with \(G=\Z_p\) acting by \(\Gamma_{S+g}\mapsto\Gamma_{S+g+1}\). It satisfies condition~(i), but not condition~(ii).

\begin{proposition}\label[proposition]{prop:obstruction}
Let \(\Gamma\) be any graph of \cref{sec:kabanov}, with any \(N\), \(e\) and \(\sigma_{ij}\).
\begin{enumerate}[label=(\alph*)]
\item Every \(\Gamma_{S+g}\) satisfies~\eqref{eq:ddg} with the parameters~\eqref{eq:param}, and for all \(a,g,h\in\Z_p\)
\[
\Gamma_{S+g+a}\Gamma_{S+h+a}^T=\Gamma_{S+g}\Gamma_{S+h}^T.
\]
\item \(\sum_{g\in\Z_p}\Gamma_{S+g}=s\,N\otimes J_n\), which is not a constant matrix.
\item Let \(W\) be a symmetric \(\BGW(w,l,\mu_W)\) over \(\Z_p\) with zero diagonal and \(\mu_W>0\). For \(i\ne h\), the \((i,h)\) block of \((W\otimes\Gamma_S)^2\) is
\[
\mu_Ws^2p^{e-2}\bigl(\kappa B_{v,n}+\lambda(J-B_{v,n})\bigr).
\]
Thus two vertices in different block rows of \(W\otimes\Gamma_S\) have \(\mu_Ws^2p^{e-2}\kappa\) or \(\mu_Ws^2p^{e-2}\lambda\) common neighbours, according as they lie in copies of \(V\) with the same index or not. Since \(\lambda<\kappa\), the matrix \(W\otimes\Gamma_S\) is not the adjacency matrix of a DDG with the classes of \cref{thm:inflation}.
\end{enumerate}
\end{proposition}

\begin{proof}
(a) Each \(S+g\) is a difference set, so the first statement is~\eqref{eq:param}. By~\eqref{eq:shifts}, \(\Gamma_{S+g}\Gamma_{S+h}=\sum_{a',b'\in S}F(b'-a'+h-g)\) depends only on \(h-g\), and all \(\Gamma_T\) are symmetric. (b) By~\eqref{eq:shifts}, each \(\Gamma_h\) occurs in exactly \(s\) of the \(\Gamma_{S+g}\). The diagonal blocks of \(N\otimes J_n\) are zero. (c) As in the proof of \cref{thm:inflation}, the \((i,h)\) block is \(\frac{\mu_W}{p}\sum_g\Gamma_{S+g}\Gamma_S=\frac{\mu_Ws}{p}(N\otimes J_n)\Gamma_S\). Every block of \(\Gamma_S\) has row and column sums \(sp^{e-1}\) or \(0\), so the \((i',k')\) block of \((N\otimes J_n)\Gamma_S\) is \(sp^{e-1}(N^2)_{i'k'}J_n\), and \(N^2=\kappa I+\lambda(J-I)\). Finally \(\lambda=\kappa(\kappa-1)/(v-1)<\kappa\).
\end{proof}

The family fails condition (ii) because all its members vanish on the same diagonal blocks. In~\cite[Section~5]{IK2003} the empty set in a McFarland tuple plays the role of a zero block, and the group moves it from one position to another. We now do the same for Kabanov's graphs.

\subsection{Kabanov's construction with \texorpdfstring{\(J-Q\)}{J-Q}}
For \(c\in\F_p\) let \(\sigma_c\) be the involution \(z\mapsto c-z\) of \(\F_p\). Consider Kabanov's graph \(\Gamma\) of \cref{con:kabanov} with a symmetric table, \(e(i,j)=e(j,i)\), and with bijections \(\sigma_{ij}=\sigma_{c_{ij}}\), where \(c_{ij}=c_{ji}\); the condition \(\sigma_{ji}=\sigma_{ij}^{-1}\) holds because \(\sigma_c\) is an involution. Then the \((i,j)\) block of \(\Gamma\) is \(N_{ij}X^{\{0\}}_u(c)\) with \(u=e(i,j)\), \(c=c_{ij}\) and
\[
X^{\{0\}}_u(c)=R_u^T\,P_{\sigma_c}\,R_u ;
\]
these are auxiliary matrices in the sense of~\cite[Section~3]{IK2026}. For the shifted graphs, \(\sigma_c\) followed by \(z\mapsto z+g\) is \(\sigma_{c+g}\), so the \((i,j)\) block of \(\Gamma_S\) is \(N_{ij}X_u(c)\) with
\begin{equation}\label{eq:Xsum}
X_u(c)=\sum_{g\in S}X^{\{0\}}_u(c+g)=R_u^T\,P_{\sigma_c}D_S\,R_u
\end{equation}
for \(i<j\), and also for \(i>j\), because the inverse of \(\sigma_{c+g}\) is \(\sigma_{c+g}\). So the \(X_u(c)\) are the blocks of the graphs \(\Gamma_S\) with a symmetric table and bijections \(z\mapsto c-z\), and \(X^{\{0\}}_u(c)\) is the case \(S=\{0\}\).

\begin{lemma}\label[lemma]{lem:blocks}
Let \(u,u'\in[\kappa]\) and \(c,c'\in\F_p\).
\begin{enumerate}[label=(\alph*)]
\item \(X_u(c)[x,y]=1\) if and only if \(\nu_u\cdot x+\nu_u\cdot y\in c+S\). In particular \(X_u(c)\) is a symmetric \((0,1)\)-matrix.
\item \(\sum_{c\in\F_p}X_u(c)=sJ_n\).
\item If \(u\ne u'\), then \(X_u(c)X_{u'}(c')^T=s^2p^{e-2}J_n\).
\item \(X_u(c)X_u(c')^T=p^{e-1}\bigl((s-\mu)R_u^TU^{c'-c}R_u+\mu J_n\bigr)\). In particular the \((x,y)\) entry of \(X_u(c)X_u(c)^T\) is \(sp^{e-1}\) if \(x-y\in H_u\) and \(\mu p^{e-1}\) otherwise.
\item \(X_u(c+1)X_{u'}(c'+1)^T=X_u(c)X_{u'}(c')^T\).
\end{enumerate}
\end{lemma}

\begin{proof}
(a) \((P_{\sigma_c}U^g)[z,w]=1\) if and only if \(w=c-z+g\), so \((P_{\sigma_c}D_S)[z,w]=1\) if and only if \(z+w\in c+S\). Now use \((R_u^TYR_u)[x,y]=Y[\nu_u\cdot x,\nu_u\cdot y]\).
(b) For fixed \(z\), \(c\mapsto\sigma_c(z)\) is a bijection, so \(\sum_cP_{\sigma_c}=J\), \(\sum_cP_{\sigma_c}D_S=JD_S=sJ_p\), and \(R_u^TJR_u=J_n\) by~\eqref{eq:system}.
(c) By~\eqref{eq:system}, \(X_u(c)X_{u'}(c')^T=p^{e-2}R_u^TP_{\sigma_c}D_SJD_S^TP_{\sigma_{c'}}^TR_{u'}=s^2p^{e-2}R_u^TJR_{u'}=s^2p^{e-2}J_n\).
(d) By~\eqref{eq:system} and \(D_SD_S^T=(s-\mu)I+\mu J\), we get \(X_u(c)X_u(c')^T=p^{e-1}R_u^T\bigl((s-\mu)P_{\sigma_c}P_{\sigma_{c'}}^T+\mu J\bigr)R_u\), and \(P_{\sigma_c}P_{\sigma_{c'}}^T=P_{\sigma_{c'}\circ\sigma_c}=U^{c'-c}\), since \(\sigma_{c'}(\sigma_c(z))=z+c'-c\). For \(c=c'\) use \(R_u^TR_u[x,y]=1\) if and only if \(x-y\in H_u\).
(e) follows from (c) and (d).
\end{proof}

\begin{proposition}\label[proposition]{prop:JQ}
Let \(Q\) be the permutation matrix of an involution of \([\kappa+1]\), and \(N=J-Q\), a symmetric \((\kappa+1,\kappa,\kappa-1)\) design. Let \(e(i,j)=e(j,i)\in[\kappa]\) be defined for \(N_{ij}=1\) such that \(j\mapsto e(i,j)\) is a bijection from \(\{j:N_{ij}=1\}\) onto \([\kappa]\), and let \(c_{ij}=c_{ji}\in\F_p\). Let \(\Gamma(Q,e,c)\) be the block matrix with \((i,j)\) block \(N_{ij}X_{e(i,j)}(c_{ij})\). Then \(\Gamma(Q,e,c)\) is a symmetric \((0,1)\)-matrix satisfying~\eqref{eq:ddg} with \(B=B_{\kappa+1,n}\) and the parameters~\eqref{eq:param} for \(\lambda=\kappa-1\),
\[
k=\kappa sp^{e-1},\qquad \lambda_1=p^{e-1}\bigl(\kappa's+(\kappa-\kappa')\mu\bigr),\qquad \lambda_2=(\kappa-1)s^2p^{e-2}.
\]
Moreover \(\lambda_1-\lambda_2=p^{e-1}\mu\), \(k-\lambda_1=p^{2e-2}(s-\mu)\) and \(k^2-(\kappa+1)p^e\lambda_2=s^2p^{2e-2}\).
\end{proposition}

\begin{proof}
Symmetry follows from \(e(i,j)=e(j,i)\), \(c_{ij}=c_{ji}\) and \cref{lem:blocks}(a). By \cref{lem:blocks}(d) and~\eqref{eq:system}, the \((i,i)\) block of \(\Gamma(Q,e,c)^2\) is
\[
\sum_{u=1}^{\kappa}p^{e-1}\bigl((s-\mu)R_u^TR_u+\mu J\bigr)=p^{e-1}\bigl((s-\mu)(p^{e-1}I+\kappa'J)+\kappa\mu J\bigr),
\]
which has diagonal entries \(p^{e-1}s\kappa=k\), since \(p^{e-1}+\kappa'=\kappa\), and off-diagonal entries \(\lambda_1\). For \(i\ne h\), the \((i,h)\) block is \(\sum_jN_{ij}N_{hj}X_{e(i,j)}(c_{ij})X_{e(h,j)}(c_{hj})^T\). Here \(e(i,j)=e(j,i)\ne e(j,h)=e(h,j)\), since row \(j\) of the table is a bijection, and the number of terms is \((N^2)_{ih}=\kappa-1\). By \cref{lem:blocks}(c) the block is \((\kappa-1)s^2p^{e-2}J\). For the last statements use \(\kappa-1=p\kappa'\), \(\kappa-\kappa'=p^{e-1}\) and \(s(s-1)=\mu(p-1)\): then \(\lambda_1-\lambda_2=p^{e-2}\bigl(p^e\mu-p\kappa's(s-1)\bigr)=p^{e-2}\mu\bigl(p^e-p(p^{e-1}-1)\bigr)=p^{e-1}\mu\), \(k-\lambda_1=p^{e-1}(\kappa-\kappa')(s-\mu)\), and \(k^2-(\kappa+1)p^e\lambda_2=s^2p^{2e-2}\bigl(\kappa^2-(\kappa+1)(\kappa-1)\bigr)\).
\end{proof}

For \(Q=I\), \(\Gamma(I,e,c)\) is the graph \(\Gamma_S\) of \cref{sec:kabanov} with \(N=J-I\), the symmetric table \(e\) and the bijections \(\sigma_{ij}=\sigma_{c_{ij}}\); note that \(\sigma_{c}^{-1}=\sigma_c\) and that \(P_{\sigma_c}D_S\) is symmetric. Conversely, every graph \(\Gamma_S\) with \(N=J-I\), a symmetric table and bijections of the form \(z\mapsto c-z\) is of this form. For \(Q\ne I\), the diagonal block in position \((i,i)\) is \(X_{e(i,i)}(c_{ii})\) for every point \(i\) moved by the involution, and it has nonzero diagonal entries by \cref{lem:blocks}(a); see \cref{rem:q}.

\subsection{The back-circulant family}
We now arrange the blocks so that a cyclic group moves the zero blocks. Let \(\mathcal T\) be the set of \((\kappa+1)\)-tuples \(T=(Z_1,\dots,Z_{\kappa+1})\) such that one \(Z_i\) is \(O_n\) and the other \(\kappa\) are \(X_1(c_1),\dots,X_\kappa(c_\kappa)\) in some order, for some \(c_1,\dots,c_\kappa\in\F_p\). Let \(\pi(X_u(c))=X_u(c+1)\) and \(\pi(O)=O\).

\begin{construction}\label[construction]{con:N}
For \(T=(Z_1,\dots,Z_{\kappa+1})\in\mathcal T\) let \(\Gamma(T)\) be the block matrix with blocks of order \(n\)
\[
\Gamma(T)_{ij}=\begin{cases}Z_{i+j-1}&\text{if }i+j\le\kappa+2,\\ \pi Z_{i+j-\kappa-2}&\text{if }i+j\ge\kappa+3,\end{cases}\qquad i,j\in[\kappa+1],
\]
and let \(\psi(T)=(Z_2,Z_3,\dots,Z_{\kappa+1},\pi Z_1)\).
\end{construction}

The block \(\Gamma(T)_{ij}\) depends only on \(i+j\). If \(Z_r=O\), the zero blocks are in the positions with \(i+j\equiv r+1\pmod{\kappa+1}\), which are the positions of the permutation matrix \(Q\) of an involution of \([\kappa+1]\); the class of the block in position \((i,j)\) and its shift are symmetric in \(i,j\), and every row contains every class once. So \(\Gamma(T)=\Gamma(Q,e,c)\) for suitable \(e\) and \(c\), and \cref{prop:JQ} applies.

\begin{lemma}\label[lemma]{lem:family}
Let \(T_0\in\mathcal T\) and \(\mathcal M=\{\Gamma(\psi^aT_0):a\in\Z\}\).
\begin{enumerate}[label=(\alph*)]
\item The map \(\psi\) acts on \(\mathcal M\) as a cyclic group \(G\) of order \((\kappa+1)p\), and \(\psi^{\kappa+1}\) applies \(\pi\) to every entry.
\item Every member of \(\mathcal M\) is symmetric and satisfies~\eqref{eq:ddg} with the parameters of \cref{prop:JQ}.
\item \(\Gamma(\psi T)\Gamma(\psi T')^T=\Gamma(T)\Gamma(T')^T\) for all \(T,T'\in\mathcal T\).
\item \(\sum_{a=0}^{(\kappa+1)p-1}\Gamma(\psi^aT_0)=\kappa sJ\).
\end{enumerate}
In particular \(\mathcal M\) and \(G\) satisfy the hypotheses of \cref{thm:inflation} with \(v=(\kappa+1)p^e\) and \(g=\kappa+1\).
\end{lemma}

\begin{proof}
(a) Clearly \(\psi^{\kappa+1}(Z_1,\dots,Z_{\kappa+1})=(\pi Z_1,\dots,\pi Z_{\kappa+1})\). If \(\psi^aT_0=T_0\), then \(a\equiv0\pmod{\kappa+1}\), because \(\psi\) moves the zero entry cyclically, and then \(a/(\kappa+1)\equiv0\pmod p\), because \(\pi\) has order \(p\) on the \(X_u(c)\); indeed \(X_u(c)\) determines \(c\), since \(S+1\ne S\). Since \(\kappa+1\equiv2\pmod p\), the orders \(\kappa+1\) and \(p\) are coprime, so \(\psi\) generates a cyclic group of order \((\kappa+1)p\). Distinct tuples give distinct matrices.

(b) \(\psi^aT_0\in\mathcal T\), so this is \cref{prop:JQ} by the remark before the lemma.

(c) Let \(T=(Z_1,\dots,Z_{\kappa+1})\). A direct check of the two cases in \cref{con:N} gives \(\Gamma(\psi T)_{ij}=\Gamma(T)_{i,j+1}\) for \(j\le\kappa\), and \(\Gamma(\psi T)_{i,\kappa+1}=\pi Z_i\), while \(\Gamma(T)_{i,1}=Z_i\). Thus \(\Gamma(\psi T)\) is obtained from \(\Gamma(T)\) by moving the first block column to the end and applying \(\pi\) to it. Hence the \((i,h)\) block of \(\Gamma(\psi T)\Gamma(\psi T')^T\) differs from that of \(\Gamma(T)\Gamma(T')^T\) only in the term \((\pi Z_i)(\pi Z'_h)^T\) in place of \(Z_iZ_h'^T\), and these are equal by \cref{lem:blocks}(e) (both are zero if one of them is \(O\)).

(d) By (c) and its proof, the \((i,j)\) block of \(\Gamma(\psi^aT_0)\), for \(a=b+(\kappa+1)c\) with \(0\le b\le\kappa\) and \(0\le c<p\), is \(\pi^{c+\epsilon}Z\), where \(Z\) is the entry of \(T_0\) in position \(i+j+b-1\) taken modulo \(\kappa+1\) and \(\epsilon\in\{0,1,2\}\) depends only on \(i,j,b\). As \(b\) runs over \(0,\dots,\kappa\), the entry \(Z\) runs over all entries of \(T_0\), and as \(c\) runs over \(\Z_p\), \cref{lem:blocks}(b) gives \(sJ\) for each of the \(\kappa\) nonzero entries and \(O\) for the zero entry.
\end{proof}

\begin{remark}\label[remark]{rem:IK}
This is the construction of~\cite[Sections~4 and~5]{IK2003} in the language of Kabanov's graphs. For a subset \(A\subseteq V\), Ionin and Kharaghani use the symmetric matrix \(M(A)\) with \(M(A)_{x,y}=1\) if and only if \(-x-y\in A\)~\cite[Section~3]{IK2003}. By \cref{lem:blocks}(a), \(X^{\{0\}}_u(c)=M(A)\) for the hyperplane \(A=\{x:\nu_u\cdot x=-c\}\), and in general \(X_u(c)=M(A)\) for the union \(A\) of the \(s\) parallel hyperplanes \(\nu_u\cdot x\in-c-S\). So for \(S=\{0\}\) the tuples in \(\mathcal T\) correspond to the McFarland \((\kappa+1)\)-tuples of~\cite[Definition~4.1]{IK2003}, \(\Gamma(T)\) is their matrix \(N(\mathcal A)\), \(\pi\) is a cyclic permutation of each parallel class, and \(\psi\) is their map; \cref{prop:JQ} is the symmetric case of~\cite[Theorem~4.1]{IK2003}. The case of a general difference set \(S\) is new.
\end{remark}

\subsection{\texorpdfstring{Why the bijections are \(z\mapsto c-z\)}{Why the bijections are z -> c-z}}
In \cref{thm:inflation} every member of \(\mathcal M\) has to be symmetric. In an arrangement in which the blocks in positions \((i,j)\) and \((j,i)\) coincide, as in \cref{con:N}, every block is then a symmetric matrix. For the blocks of Kabanov's graphs this has a strong consequence.

\begin{lemma}\label[lemma]{lem:symblock}
Let \(u,u'\in[\kappa]\) and let \(\varphi\) be a permutation of \(\F_p\). Then \(R_u^TP_\varphi R_{u'}\) is symmetric if and only if \(u=u'\) and \(\varphi\) is an involution.
\end{lemma}

\begin{proof}
The \((x,y)\) entry is \(1\) if and only if \(\nu_{u'}\cdot y=\varphi(\nu_u\cdot x)\). If \(u\ne u'\), the vectors \(\nu_u,\nu_{u'}\) are linearly independent. Choose \(a\ne\varphi(0)\), a point \(x\) with \(\nu_u\cdot x=0\) and \(\nu_{u'}\cdot x=a\), and a point \(y\) with \(\nu_u\cdot y=0\) and \(\nu_{u'}\cdot y=\varphi(0)\). Then the \((x,y)\) entry is \(1\) and the \((y,x)\) entry is \(0\). If \(u=u'\), the entry depends only on \(z=\nu_u\cdot x\) and \(w=\nu_u\cdot y\), which take all values, so the matrix is symmetric if and only if \(w=\varphi(z)\Leftrightarrow z=\varphi(w)\) for all \(z,w\), that is, \(\varphi=\varphi^{-1}\).
\end{proof}

So both sides of every block must use the same class, the table is symmetric, and every bijection is an involution. To satisfy condition~(ii), the group must moreover move each block \(R_u^TP_\varphi R_u\) through its translates \(R_u^TP_{\varphi}U^cR_u\), \(c\in\F_p\), whose sum is \(J_n\), as \(\pi\) does; all of these have to be symmetric.

\begin{proposition}\label[proposition]{prop:forced}
Let \(\varphi\) be a permutation of \(\F_p\) such that \(z\mapsto\varphi(z)+c\) is an involution for every \(c\in\F_p\). Then \(\varphi(z)=\varphi(0)-z\) for all \(z\).
\end{proposition}

\begin{proof}
For \(c=0\), \(\varphi\) is an involution. For general \(c\), \(\varphi(\varphi(z)+c)+c=z\) for all \(z\). Put \(w=\varphi(z)\), so \(z=\varphi(w)\); then \(\varphi(w+c)=\varphi(w)-c\) for all \(w,c\), and \(w=0\) gives the claim.
\end{proof}

Conversely, the maps \(z\mapsto c-z\) are involutions, and their translates are again of this form. This is the subclass of Kabanov's graphs that we inflate: a symmetric table, bijections \(z\mapsto c-z\), and a difference set \(S\) of shifts.

\begin{remark}\label[remark]{rem:other}
Kabanov's graphs with other bijections, for instance the maps \(z\mapsto z+c\) with \(c\ne0\), have the same parameters, but by \cref{lem:symblock,prop:forced}, in an arrangement in which the blocks in positions \((i,j)\) and \((j,i)\) coincide, a family containing such a matrix and closed under the translations of the parallel classes has non-symmetric members. We do not know whether a different group or a different arrangement can inflate them.
\end{remark}

\section{The main theorem}\label{sec:main}

\begin{theorem}\label{thm:main}
Let \(p\) be an odd prime and \(e\ge2\) such that \(\kappa=(p^e-1)/(p-1)\) is a prime power, let \(\kappa'=(p^{e-1}-1)/(p-1)\), and let \(S\subseteq\Z_p\) be a \((p,s,\mu)\) difference set with \(1\le s\le p-1\). Then for every positive integer \(t\) there is a divisible design graph with parameters
\[
\begin{aligned}
v&=p^e\,\frac{\kappa^{4t}-1}{\kappa-1}, & k&=s\kappa^{4t-1}p^{e-1}, & m&=\frac{\kappa^{4t}-1}{\kappa-1},\\
\lambda_1&=\kappa^{4t-2}p^{e-1}\bigl(\kappa's+(\kappa-\kappa')\mu\bigr), & \lambda_2&=s^2\kappa^{4t-2}(\kappa-1)p^{e-2}, & n&=p^e .
\end{aligned}
\]
It satisfies \(\lambda_1-\lambda_2=\kappa^{4t-2}p^{e-1}\mu\); thus it is strongly regular if \(s=1\) and a proper divisible design graph if \(s\ge2\).
\end{theorem}

\begin{proof}
Let \(\mathcal M\) and \(G\) be as in \cref{lem:family}, and put \(q=\kappa^2\), \(N=|G|=(\kappa+1)p\). Since \(\kappa-1=p\kappa'\), \(N\) divides \(\kappa^2-1=q-1\), and \(q(q-1)/N=\kappa^2\kappa'\) is even, because \(\kappa\equiv e\) and \(\kappa'\equiv e-1\pmod2\). By \cref{thm:bgw} there is a symmetric \(\BGW\bigl(\frac{\kappa^{4t}-1}{\kappa^2-1},\kappa^{4t-2},\kappa^{4t-2}-\kappa^{4t-4}\bigr)\) over \(G\) with zero diagonal. By \cref{prop:JQ}, \(k^2/(k^2-v\lambda_2)=\kappa^2s^2p^{2e-2}/(s^2p^{2e-2})=q\) for \(v=(\kappa+1)p^e\), so~\eqref{eq:cond} holds by \cref{rem:q}. \Cref{thm:inflation} gives a DDG on \(\frac{\kappa^{4t}-1}{\kappa^2-1}(\kappa+1)p^e\) vertices with the parameters of \cref{prop:JQ} multiplied by \(l=\kappa^{4t-2}\), with \(\frac{\kappa^{4t}-1}{\kappa^2-1}(\kappa+1)\) classes of size \(p^e\). The difference \(\lambda_1-\lambda_2\) follows from \cref{prop:JQ}.
\end{proof}

The condition that \(\kappa\) is a prime power is used only to obtain \(W\) from \cref{thm:bgw}; by \cref{rem:q}, any symmetric \(\BGW\) with zero diagonal over a cyclic group of order \((\kappa+1)p\) whose parameters satisfy~\eqref{eq:cond} gives a DDG in the same way.

For \(s=1\), the parameters are those of~\cite[Theorem~5.1]{IK2003} with \(q\), \(d+1\), \(r\), \(m\) there replaced by \(p\), \(e\), \(\kappa\), \(t\), and by \cref{rem:IK} the construction is theirs. The first new cases are \(S=\F_p^*\), for which the base matrices are back-circulant rearrangements of Kabanov's graphs \(\Gamma'\), and, for \(p\equiv3\pmod4\), the quadratic residues and the quadratic residues with \(0\).

\begin{remark}
For \(S=\F_p^*\) we have \(X_u(c)=J_n-X^{\{0\}}_u(c)\), so the tuples for \(\F_p^*\) are obtained from those for \(\{0\}\) by complementing the nonzero entries and keeping the zero entry. Complementing the zero entry as well, that is, replacing \(O\) by \(J_n\), gives the symmetric designs and the strongly regular graphs of~\cite[Theorem~5.2]{IK2003}, under the condition that \(p^e+p-1\) is a prime power. Keeping the zero entry gives a divisible design instead, and the condition becomes that \(\kappa\) is a prime power.
\end{remark}

The graphs of \cref{thm:main} decompose into strongly regular graphs, in the same way as the graphs \(\Gamma_S\) decompose into the \(\Gamma_g\).

\begin{proposition}\label[proposition]{prop:union}
Let \(T_0^{\{0\}}=(X^{\{0\}}_1(c_1),\dots,X^{\{0\}}_\kappa(c_\kappa),O)\) be a tuple for \(S=\{0\}\), up to the order of the entries, and for \(g\in\Z_p\) let \(T_g^{\{0\}}\) be the tuple obtained by applying \(\pi^g\) to every entry, so that \(T_g^{\{0\}}=\psi^{(\kappa+1)g}T_0^{\{0\}}\). For a difference set \(S\), let \(T_S\) be the tuple obtained from \(T_0^{\{0\}}\) by replacing every \(X^{\{0\}}_u(c)\) by \(X_u(c)\), and let \(W\) be as in the proof of \cref{thm:main} for \(S\). Then
\[
W\otimes\Gamma(T_S)=\sum_{g\in S}W\otimes\Gamma(T_g^{\{0\}}),
\]
where the inflation on the right is taken in the family of \cref{lem:family} for \(\{0\}\) and the same \(W\). Each summand is a strongly regular graph of~\cite[Theorem~5.1]{IK2003}, and the summands are pairwise edge-disjoint.
\end{proposition}

\begin{proof}
By~\eqref{eq:Xsum}, \(X_u(c)=\sum_{g\in S}X^{\{0\}}_u(c+g)\), and \(\pi\) commutes with these sums. Hence \(\Gamma(\psi^aT_S)=\sum_{g\in S}\Gamma(\psi^aT^{\{0\}}_g)\) for every \(a\), and the identity follows because the group \(G\) is the same for both families. The summands are \((0,1)\)-matrices whose sum is a \((0,1)\)-matrix, so they are edge-disjoint, and each is strongly regular by \cref{thm:main} with \(s=1\).
\end{proof}

In particular, for \(S=\F_p^*\) the graph of \cref{thm:main} is \(W\otimes\Gamma(T_{\F_p})-W\otimes\Gamma(T^{\{0\}}_0)\), where \(\Gamma(T_{\F_p})=(J-Q)\otimes J_n\) and \(Q\) is the permutation matrix of the positions of the zero entry. This is the inflated form of the fact that the complement of Kabanov's graph \(\Gamma'\) inside \(N\otimes J\) is a strongly regular graph when \(N=J-I\)~\cite[Theorem~4.2]{IK2026}. Note that the union of strongly regular graphs is a DDG here because of \cref{lem:blocks}(d) and the balance of \(W\), not because of the decomposition alone.

\section{Examples}\label{sec:examples}

The values of \(\kappa=(p^e-1)/(p-1)\) that are prime powers include \(\kappa=4,13,121\) for \(p=3\) and \(e=2,3,5\), \(\kappa=31\) for \(p=5\), \(e=3\), \(\kappa=2801\) for \(p=7\), \(e=5\), and \(\kappa=p+1\) for \(e=2\) and every Mersenne prime \(p\). Since Mersenne primes are \(\equiv3\pmod4\), the case \(e=2\) always has the nontrivial difference sets of quadratic residues and of quadratic residues with \(0\). \Cref{tab:ex} lists the smallest proper examples, with \(t=1\).

\begin{table}[ht]
\centering\small
\begin{tabular}{cccrrrrrr}
\toprule
\(p\) & \(e\) & \(S\) & \(v\) & \(k\) & \(\lambda_1\) & \(\lambda_2\) & \(m\) & \(n\)\\
\midrule
\(3\) & \(2\) & \(\{1,2\}\) & 765 & 384 & 240 & 192 & 85 & 9\\
\(7\) & \(2\) & \(\{1,2,4\}\) & 28665 & 10752 & 4480 & 4032 & 585 & 49\\
\(7\) & \(2\) & \(\{0,1,2,4\}\) & 28665 & 14336 & 8064 & 7168 & 585 & 49\\
\(7\) & \(2\) & \(\F_7^*\) & 28665 & 21504 & 18368 & 16128 & 585 & 49\\
\(3\) & \(3\) & \(\{1,2\}\) & 64260 & 39546 & 25857 & 24336 & 2380 & 27\\
\(5\) & \(3\) & \(\F_5^*\) & 3848000 & 2979100 & 2378475 & 2306400 & 30784 & 125\\
\bottomrule
\end{tabular}
\caption{The smallest proper divisible design graphs of \cref{thm:main}, with \(t=1\). The base matrices \(\Gamma(T)\) for the first two rows are incidence matrices of symmetric divisible designs with parameters \((45,24,15,12,5,9)\) and \((441,168,70,63,9,49)\).}\label{tab:ex}
\end{table}

\begin{example}
Let \(p=3\), \(e=2\), so \(\kappa=4\) and \(G\) is cyclic of order \(15\). For \(S=\{1,2\}=\F_3^*\) we have \(D_S=J_3-I_3\), so \(X_u(c)=J_9-X^{\{0\}}_u(c)\) is the complement of an auxiliary matrix of \(\AG(2,3)\), and the matrices \(\Gamma(T)\) are incidence matrices of symmetric divisible designs with parameters \((45,24,15,12,5,9)\). With the symmetric \(\BGW(17,16,15)\) over \(\F_{16}^*\), \cref{thm:main} gives a \(\DDG(765,384,240,192,85,9)\), which by \cref{prop:union} is the edge-disjoint union of two copies of the \(\SRG(765,192,48,48)\) of~\cite[Remark~5.1]{IK2003}. \Cref{app:765} carries out this example step by step.
\end{example}

We compared the parameters of \cref{thm:main} with \(2\le s\le p-1\) with the parameter families of the known constructions of divisible design graphs in~\cite{HKM2011,Kabanov2022,Kabanov2026DM,Kabanov2026JCD,IK2026,DGHS2024,BG2024,GK2023,CS2021,MR2026,Ryabov2026,DGMX2026,DGX2026} and the classification~\cite{PS2022}, for \(t\in\{1,2\}\) and \(p^e\le10^5\), and did not find them. For several families this holds for all parameters: for instance, the number of classes \((\kappa^{4t}-1)/(\kappa-1)\) is divisible by \((\kappa+1)(\kappa^2+1)\) and is therefore not a prime power, which excludes~\cite{DGMX2026}, and the valency \(k\) exceeds \(n^2=p^{2e}\), whereas it is less than \(n^2\) in~\cite[Theorems~1 and~3]{Kabanov2022}, \cite[Theorem~1]{Kabanov2026DM} and~\cite[Construction~1]{GK2023}.

\section*{Acknowledgments}
The work of Keita Ishizuka is supported by JSPS KAKENHI Grant Numbers JP25KK0004 and JP25K17290. Hadi Kharaghani was supported by the Natural Sciences and Engineering Research Council of Canada (NSERC).

\appendix
\section{\(\DDG(765,384,240,192,85,9)\) step by step}\label{app:765}

We follow \cref{sec:family,sec:main} for \(p=3\), \(e=2\) and \(S=\{1,2\}\). Then \(\kappa=4\), \(\kappa'=1\), \(s=2\), and \(S\) is a \((3,2,1)\) difference set, so \(\mu=1\).

\subsection*{Step 1: the four parallel classes}
Order the points of \(V=\F_3^2\) as \((0,0),(0,1),(0,2),(1,0),\dots,(2,2)\), and take
\[
\nu_1=(0,1),\quad\nu_2=(2,1),\quad\nu_3=(1,1),\quad\nu_4=(1,0).
\]
With \(U\) the \(3\times3\) matrix with \(U[c,c+1]=1\), the incidence matrices \(R_u[c,x]=1\Leftrightarrow\nu_u\cdot x=c\) are
\[
R_1=[I\ I\ I],\quad R_2=[I\ U\ U^2],\quad R_3=[I\ U^2\ U],\quad R_4=I_3\otimes(1\ 1\ 1),
\]
the matrices \(R_0,R_1,R_2,R_\infty\) of~\cite[Appendix~A]{IK2026}. They satisfy~\eqref{eq:system}: \(R_uR_u^T=3I_3\), \(R_uR_{u'}^T=J_3\) for \(u\ne u'\), and \(\sum_uR_u^TR_u=3I_9+J_9\).

\subsection*{Step 2: the blocks \(X_u(c)\)}
Here \(D_S=U+U^2=J_3-I_3\), so
\[
X_u(c)=R_u^TP_{\sigma_c}(J_3-I_3)R_u=J_9-X^{\{0\}}_u(c),\qquad X^{\{0\}}_u(c)=R_u^TP_{\sigma_c}R_u,
\]
the complement of an auxiliary matrix. By \cref{lem:blocks}(a), \(X_u(c)[x,y]=1\) if and only if \(\nu_u\cdot(x+y)\ne c\). For instance, with \(Q_3=P_{\sigma_0}=\left(\begin{smallmatrix}1&0&0\\0&0&1\\0&1&0\end{smallmatrix}\right)\),
\[
X^{\{0\}}_1(0)=J_3\otimes Q_3,\qquad X^{\{0\}}_4(0)=Q_3\otimes J_3,
\]
since \(R_1^TYR_1=J_3\otimes Y\) and \(R_4^TYR_4=Y\otimes J_3\). Then
\[
X_1(0)X_1(0)^T=(J_9-J_3\otimes Q_3)^2=9J_9-6J_9+3J_3\otimes I_3=3J_9+3\,J_3\otimes I_3,
\]
whose \((x,y)\) entry is \(6\) if \(x-y\in H_1\) and \(3\) otherwise. This is \cref{lem:blocks}(d) with \(sp^{e-1}=6\), \(\mu p^{e-1}=3\) and \(R_1^TR_1=J_3\otimes I_3\). For \(u\ne u'\), \(X_u(c)X_{u'}(c')^T=4J_9\) by \cref{lem:blocks}(c) with \(s^2p^{e-2}=4\).

\subsection*{Step 3: the matrix \(\Gamma(T_0)\)}
\begin{figure}[ht]
\centering
\includegraphics[width=0.6\textwidth]{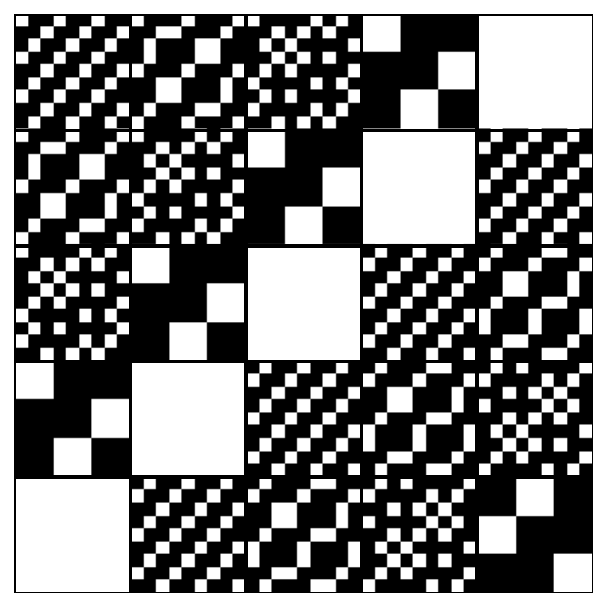}
\caption{The matrix \(\Gamma(T_0)\) of \cref{app:765}. A black cell is a \(1\); the thick lines separate the five blocks of size \(9\), whose rows and columns are the points of \(\F_3^2\) in the order of Step~1. The white blocks on the antidiagonal are the zero blocks.}\label{fig:n45}
\end{figure}

Take \(T_0=(X_1(0),X_2(0),X_3(0),X_4(0),O)\). By \cref{con:N}, \(\Gamma(T_0)\) is the \(5\times5\) block matrix of order \(45\)
\[
\begin{pmatrix}
X_1(0)&X_2(0)&X_3(0)&X_4(0)&O\\
X_2(0)&X_3(0)&X_4(0)&O&X_1(1)\\
X_3(0)&X_4(0)&O&X_1(1)&X_2(1)\\
X_4(0)&O&X_1(1)&X_2(1)&X_3(1)\\
O&X_1(1)&X_2(1)&X_3(1)&X_4(1)
\end{pmatrix},
\]
shown in \cref{fig:n45}. It is the matrix \(\Gamma(Q,e,c)\) of \cref{prop:JQ} with \(Q\) the back-identity matrix of order \(5\): the zero blocks lie on the antidiagonal, so four of the five diagonal blocks are not zero. Its diagonal is not zero either: \(X_u(c)[x,x]=1\) if and only if \(\nu_u\cdot2x\ne c\), so each of the four nonzero diagonal blocks has \(6\) ones on its diagonal. Every block row contains each class once and one zero block. By \cref{lem:blocks}(d) and Step~1, the \((i,i)\) block of \(\Gamma(T_0)^2\) is
\[
\sum_{u=1}^{4}3\bigl(R_u^TR_u+J_9\bigr)=3(3I_9+J_9)+12J_9=24I_9+15(J_9-I_9).
\]
For \(i\ne h\), the block rows \(i\) and \(h\) have their zero blocks in different columns, and in the remaining three columns the two blocks belong to different classes, so the \((i,h)\) block is \(3\cdot4J_9=12J_9\). Hence
\[
\Gamma(T_0)^2=24I+15(B-I)+12(J-B),\qquad B=I_5\otimes J_9,
\]
so \(\Gamma(T_0)\) is the incidence matrix of a symmetric divisible design with the parameters \((45,24,15,12,5,9)\) given by \cref{prop:JQ}.

\subsection*{Step 4: the family of \(15\) matrices}
The map \(\psi\) moves the first entry to the end and applies \(\pi\) to it:
\[
\begin{aligned}
\psi T_0&=(X_2(0),X_3(0),X_4(0),O,X_1(1)),\quad\dots,\\
\psi^5T_0&=(X_1(1),X_2(1),X_3(1),X_4(1),O).
\end{aligned}
\]
Thus \(\psi^5\) adds \(1\) to every \(c\), and \(\psi\) has order \(15\). The zero blocks of \(\Gamma(\psi^aT_0)\) lie on the antidiagonal \(i+j\equiv 6-a\pmod5\), so they move with \(a\). The \(15\) matrices \(\Gamma(\psi^aT_0)\) are symmetric, all satisfy the equation of Step~3, and \(\Gamma(\psi^aT_0)\Gamma(\psi^bT_0)^T\) depends only on \(b-a\) (\cref{lem:family}). Their sum is \(8J_{45}\): each block position receives each of the \(15\) matrices \(\pi^cZ\), \(Z\in T_0\), \(c\in\F_3\), once, and \(\sum_cX_u(c)=2J_9\) for each \(u\). This is the step that fails for the shifted family of \cref{prop:obstruction}, whose members all vanish on the diagonal blocks.

\subsection*{Step 5: the weighing matrix}
Let \(\F_{16}=\F_2[\omega]/(\omega^4+\omega+1)\), and order its elements as \(a_1=0\), \(a_{i}=\omega^{i-2}\) for \(2\le i\le16\). The matrix \(W\) of order \(17\) with
\[
\begin{gathered}
W_{ij}=a_i-a_j\quad(i,j\le16),\\
W_{i,17}=W_{17,i}=1\quad(i\le16),\qquad W_{17,17}=0
\end{gathered}
\]
is the \(\BGW(17,16,15)\) over \(\F_{16}^*\) of \cref{thm:bgw}, and it is symmetric because \(-1=1\) in \(\F_{16}\). Writing each nonzero entry as \(\omega^a\) and recording \(a\in\Z_{15}\) (and \(\ast\) for a zero entry), the first two rows are
\[
\begin{aligned}
&\ast,\ 0,\ 1,\ 2,\ 3,\ 4,\ 5,\ 6,\ 7,\ 8,\ 9,\ 10,\ 11,\ 12,\ 13,\ 14,\ 0,\\
&0,\ \ast,\ 4,\ 8,\ 14,\ 1,\ 10,\ 13,\ 9,\ 2,\ 7,\ 5,\ 12,\ 11,\ 6,\ 3,\ 0.
\end{aligned}
\]
For any two rows, the differences of these exponents over the \(15\) common nonzero columns take every value of \(\Z_{15}\) exactly once. We let \(\omega\) act as \(\psi\), so that \(\omega^a\) maps \(\Gamma(T_0)\) to \(\Gamma(\psi^aT_0)\).

\subsection*{Step 6: the graph}
The adjacency matrix \(W\otimes\Gamma(T_0)\) is the \(17\times17\) block matrix of order \(765\) whose \((i,j)\) block is \(\Gamma(\psi^aT_0)\) if \(W_{ij}=\omega^a\), and \(O_{45}\) if \(i=j\). It has zero diagonal because \(W\) does, although \(\Gamma(T_0)\) does not. By the proof of \cref{thm:inflation}, a diagonal block of its square is \(16\,\Gamma(T_0)^2\), and an off-diagonal block is
\[
\sum_{a\in\Z_{15}}\Gamma(\psi^aT_0)\Gamma(T_0)=8J_{45}\Gamma(T_0)=192J_{45},
\]
by the balance of \(W\) and Step~4. The equation~\eqref{eq:cond} reads \(15\cdot24^2=45\cdot16\cdot12\); equivalently \(k^2/(k^2-v\lambda_2)=576/36=16=q\). Hence
\[
(W\otimes\Gamma(T_0))^2=384I+240(B'-I)+192(J-B'),\qquad B'=I_{85}\otimes J_9,
\]
and \(W\otimes\Gamma(T_0)\) is a \(\DDG(765,384,240,192,85,9)\).

\subsection*{Step 7: the two strongly regular graphs}
For \(g\in\F_3\) let
\[
T^{\{0\}}_g=(X^{\{0\}}_1(g),X^{\{0\}}_2(g),X^{\{0\}}_3(g),X^{\{0\}}_4(g),O).
\]
Then \(\Gamma(T^{\{0\}}_g)\) is a symmetric \((45,12,3)\) design, and the same \(W\) inflates it to an \(\SRG(765,192,48,48)\), the graph of~\cite[Remark~5.1]{IK2003}. Since \(X_u(0)=X^{\{0\}}_u(1)+X^{\{0\}}_u(2)\), \cref{prop:union} gives
\[
W\otimes\Gamma(T_0)=W\otimes\Gamma(T^{\{0\}}_1)+W\otimes\Gamma(T^{\{0\}}_2),
\]
so the \(\DDG(765,384,240,192,85,9)\) is the edge-disjoint union of two of these strongly regular graphs. Adding the third one, \(W\otimes\Gamma(T^{\{0\}}_0)\), gives the inflation of the family of the matrices \((J_5-Q_a)\otimes J_9\), where \(Q_a\) is the permutation matrix of the positions of the zero blocks of \(\Gamma(\psi^aT_0)\).

\end{document}